\documentclass{elsarticle}%
\usepackage{amsmath}
\usepackage{amsfonts}
\usepackage{hyperref}
\usepackage{amsthm}

\usepackage{amssymb}
\usepackage{bbold}
\usepackage{mathtools}
\usepackage{xcolor}
\usepackage{soul}
\usepackage{mathrsfs}
\usepackage{tabularx}
\usepackage[top=1in, bottom=1in, left=1in, right=1in]{geometry}
\usepackage{graphicx}
\providecommand{\U}[1]{\protect\rule{.1in}{.1in}}

\newtheorem{theorem}{Theorem}[section]
\newtheorem{lemma}{Lemma}[section]
\newtheorem{corollary}{Corollary}[section]

\theoremstyle{definition}
\newtheorem{definition}{Definition}[section]
\theoremstyle{remark}
\newtheorem{remark}{Remark}[section]

\numberwithin{equation}{section}
\begin{document}
    \begin{frontmatter}
\title{Lucas Numbers as Sums of Three Distinct Powers of Another Lucas Number}



\author[1]{Seyran S. Ibrahimov}
\ead{seyranibrahimov1@gmail.com}
\ead{seyran.ibrahimov@emu.edu.tr}
\author[1]{Nazim I. Mahmudov}
\ead{nazim.mahmudov@emu.edu.tr}

\address [1] {Department of Mathematics, Eastern Mediterranean University, Mersin 10, 99628, T.R. North Cyprus, Turkey}



\begin{abstract}
The Lucas numbers begin with \(L_0=2\) and \(L_1=1\), and each subsequent term is the sum of the two preceding terms. In this paper, we prove that no Lucas number can be expressed as a sum of three distinct powers of another Lucas number \(L_m\geq 3\), provided that the smallest of the three exponents is at least 2.
\end{abstract}


\end{frontmatter}
\section{Introduction}
The Fibonacci sequence $(F_n)_{n\geq 0}$ and the Lucas sequence
$(L_n)_{n\geq 0}$ are given by the recurrences
\[
    F_0=0,\quad F_1=1,\quad F_n=F_{n-1}+F_{n-2},\quad n\geq 2,
\]
and
\[
    L_0=2,\quad L_1=1,\quad L_n=L_{n-1}+L_{n-2},\quad n\geq 2.
\]
Many authors have studied the problem of finding all terms of these
sequences having a special representation. A notable result is due to
Bugeaud, Mignotte and Siksek~\cite{4}, who proved that the only perfect
powers with exponent larger than $1$ among the Fibonacci and Lucas numbers
are $0,1,8,144$ and $1,4$, respectively. Together with Luca, the same
authors later showed that the only Fibonacci numbers lying at distance one
from a perfect power are $0,1,2,3,5$ and $8$ (see~\cite{3}).
A related problem asks for terms of these sequences of the form
$p^a\pm p^b+1$ or $p^a\pm p^b$, where $p$ is a prime.
Luca and Szalay~\cite{11} and Luca and St\u{a}nic\u{a}~\cite{10} showed
that the corresponding equations
\[
    F_n=p^a\pm p^b+1
    \qquad\text{and}\qquad
    F_n=p^a\pm p^b,
\]
respectively, have only finitely many positive integer solutions
$(n,p,a,b)$ with $n\ge 3$ and $a\ge\max\{2,b\}$, where the prime $p$
is also unknown. Closest to the equation studied here is the work of
Peth\H{o} and Tichy~\cite{16}, who, for a given prime $p$, obtained a bound
on the number of solutions of the Diophantine equation
\[
  F_n = p^a + p^b + p^c
\]
in integers $n\ge 1$ and $a>b>c\ge 0$.

Another line of research asks which terms of recurrence sequences can be written as a sum or difference of different powers of terms of the same or another recurrence sequence. Ibrahimov and
Mahmudov \cite{6} proved that the equation
\[
    L_m^{n+k}+L_m^n=L_r
\]
has no solutions in positive integers $r,m,n,k$ with $m\geq 2$. In a related paper~\cite{7}, the same authors studied the equation
\[
    F_n=F_\ell^k\bigl(F_\ell^m-1\bigr)
\]
and proved that, for positive integers $n,m,k,\ell$ with $k\ge 2$ and
$\ell\ge 3$, its only solution is $(n,\ell,k,m)=(6,3,3,1)$.

In this paper, we consider the equation
\begin{equation}\label{eq.main}
L_r = L_m^{n+k+\ell} + L_m^{n+k} + L_m^{n}
\end{equation}
in positive integers $r,m,n,k,\ell$ with $m,n\ge 2$ and $k,\ell\ge 1$. Our main
result is the following.

\begin{theorem}\label{maint}
Equation \eqref{eq.main} has no solutions in positive integers
$r,m,n,k,\ell$ satisfying $m,n\geq 2$ and
$k,\ell\geq 1$.
\end{theorem}

Our approach combines a divisibility property of Lucas numbers, lower bounds for linear forms in logarithms (due to Matveev and Laurent), and Legendre and Baker--Davenport type techniques based on continued fractions to reduce the resulting bounds, followed by a final computational verification.
\section{Preliminaries}
In this section, we recall some basic properties of the Lucas numbers,
together with the auxiliary results that will be used in the proof of
Theorem~\ref{maint}.

\subsection{Some properties of Lucas numbers}
\begin{lemma}[Binet formulas \cite{8}]\label{Binet}
Let $\alpha=\frac{1+\sqrt{5}}{2}$ and $\kappa=\frac{1-\sqrt{5}}{2}$.
Then, for all integers $n\ge 0$,
\[
    F_n=\frac{\alpha^n-\kappa^n}{\alpha-\kappa},
    \qquad
    L_n=\alpha^n+\kappa^n .
\]
\end{lemma}

The following bounds for the Lucas numbers follow directly from their Binet formula (Lemma~\ref{Binet}).

\begin{corollary}[\cite{8}]\label{gineq}
\[
\alpha^{n-1}\leq L_n<\alpha^{n+1},
\qquad n\geq 1.
\]
\end{corollary}
We next recall a result concerning the exact divisibility of Lucas numbers.
For integers $a\geq 2$, $t\geq 0$, and $b\geq 1$, we write $a^{t} \parallel b$ and say that
$a^{t}$ \emph{exactly divides} $b$ if $a^{t} \mid b$ and $a^{t+1} \nmid b$.
The following lemma is a reformulation of \cite[Theorem~3.3]{14}, stated in the form we need.
\begin{lemma}\label{ED}
Let $n,m,r$ be positive integers with $n\geq 2$ and $m\geq 2$.
If $L_m^n\parallel L_r$, then $m\not\equiv 0\pmod{3}$,
$\frac{r}{m}$ is an odd integer, and $L_m^{n-1}\parallel \frac{r}{m}$.
\end{lemma}
\subsection{Bounds for \texorpdfstring{$m$ and $n$}{m and n} in terms of \texorpdfstring{$\log r$}{log r}}
From equation \eqref{eq.main} we get $L_m^{n}\mid L_r$, and
\[
  L_r=L_m^{n}B_0,\qquad B_0=1+L_m^{k}+L_m^{k+\ell}\equiv 1\pmod{L_m}.
\]
Since $L_m\ge 3$, we have $L_m\nmid B_0$, hence $L_m^{n}\parallel L_r$. By
Lemma~\ref{ED},
\begin{align}\label{m}
  m\not\equiv 0\pmod 3,\qquad \frac{r}{m}\ \text{is an odd integer},\qquad
  L_m^{n-1}\parallel \frac{r}{m}.
\end{align}

\begin{align*}
    m\,L_m^{n-1} \le r.
\end{align*}
Using the inequality $L_m > \alpha^{m-1}$ from Corollary~\ref{gineq} in the inequality above, we obtain, for all $m \ge 2$ and $n \ge 2$,

\begin{equation}\label{2.1}
  \log m+(n-1)(m-1)\log\alpha<\log r .
\end{equation}
\begin{remark}\label{n=1}
Lemma~\ref{ED} requires $n\ge 2$, which is why the main theorem is stated
under the same restriction. For $n=1$ we have $L_m\parallel L_r$, which
implies that $\frac{r}{m}$ is odd. Consequently, we cannot derive an
inequality of the type~\eqref{2.1}, and different ideas are needed to solve
equation~\eqref{eq.main} in this case.
\end{remark}

\subsection{Linear forms in logarithms
and reduction tools}
Throughout the proof, we use lower bounds for
nonzero linear forms in logarithms of algebraic numbers. Before we can formulate such inequalities we need the notion of height of an algebraic number recalled below.

Let $z$ be an algebraic number of degree $d$ over $\mathbb{Q}$, and let
\[
a_{0}x^{d}+a_{1}x^{d-1}+\cdots+a_{d}
= a_{0}\prod_{i=1}^{d}\bigl(x-z^{(i)}\bigr)
\]
be its minimal primitive polynomial over $\mathbb{Z}$, where $a_{0}>0$, and
$z^{(1)},z^{(2)},\dots,z^{(d)}$ are the conjugates of $z$.

\begin{definition}
The logarithmic height of $z$ is defined by
\begin{align*}
h(z)=\frac{1}{d}\bigg(\log a_{0}+\sum_{i=1}^{d} \log\big(\max\lbrace \vert z^{(i)}\vert,1\rbrace\big)\bigg)
\end{align*}
\end{definition}
In \cite[Theorem 9.4]{4}, the following lemma is deduced from Corollary 2.3
of Matveev \cite{12}.
\begin{lemma}\label{Matveev}
Assume that $\xi_{1},\dots, \xi_{s}$ are positive algebraic numbers in a real algebraic number field $\mathbb{K}$ of degree $d_\mathbb{K}$, $c_{1},\dots, c_{s}$ are rational integers, and
\begin{align*}
\Delta := \xi_{1}^{c_1}\dots \xi_s^{c_s}-1\not=0.
\end{align*}
Then
\begin{align} \label{Matveev ineq}
\vert \Delta\vert > \exp \bigg(-1.4 \cdot 30^{s+3} \cdot s^{4.5} \cdot d_\mathbb{K}^{2}(1+\log d_\mathbb{K})(1+\log T)A_{1}\dots A_{s}\bigg),
\end{align}
where $T\geq \max\lbrace \vert c_1\vert ,\dots, \vert c_s\vert\rbrace$, and $A_{j}\geq \max\lbrace d_\mathbb{K}h(\xi_{j}), \vert \log \xi_{j}\vert, 0.16\rbrace$, for all $j=1,\dots,s$.
\end{lemma}
The next lemma is a consequence of Theorem~2 of Laurent
\cite[Corollary~2]{9}.
\begin{lemma}[Laurent]\label{Laurent}
Let $\gamma_1 > 1$ and $\gamma_2 > 1$ be two real multiplicatively independent algebraic numbers, and let $b_1, b_2 \in \mathbb{Z}$ not both zero. Set
\[
\Lambda = b_2 \log \gamma_2 - b_1 \log \gamma_1.
\]
Let $D := [\mathbb{Q}(\gamma_1, \gamma_2) : \mathbb{Q}]$. Define
\[
h_i \ge \max\left\{ h(\gamma_i), \frac{\log \gamma_i}{D}, \frac{1}{D} \right\}, \quad i=1,2,
\]
and
\[
b' \ge \frac{|b_1|}{D h_2} + \frac{|b_2|}{D h_1}.
\]
Then
\begin{align}\label{Laurent-ineq}
\log |\Lambda| \ge -17.9 \cdot D^4 
\left( \max\left\{ \log b' + 0.38, \frac{30}{D}, \frac{1}{2} \right\} \right)^2 h_1 h_2.
\end{align}
\end{lemma}

Dujella and Peth\H{o}~\cite{5} proposed a modification of a result originally introduced by Baker and Davenport~\cite{1}, which has been widely applied to reduce large upper bounds for the variables in Diophantine equations. We next state a similar lemma due to Bravo et al.\ (see \cite[Lemma~1]{2}), which will be employed to further reduce the upper bounds for the variables in equation~\eqref{eq.main}.

Let $\|x\|$ denote the distance from a real number $x$ to the nearest integer, that is,
\[
\|x\|=\min\{|x-n|:n\in\mathbb Z\}.
\]
\begin{lemma}\label{BD}
Let $M$ be a positive integer, $\frac{P}{Q}$ be a convergent of the continued fraction of the irrational $\Gamma$ such that $Q>6M$, and let $A,B,\mu$ be some real numbers with $A>0$ and $B>1$. If $\varepsilon=\Vert \mu Q \Vert-M\Vert \Gamma Q\Vert>0$, then there is no solution to the inequality 
\begin{align}\label{reduction}
0<\vert u\Gamma-v+\mu\vert<AB^{-\omega},
\end{align}
in positive integers $u,v$ and $\omega$ with 
\begin{align*}
u\leq M\quad and \quad \omega\geq \frac{\log(\frac{AQ}{\varepsilon})}{\log B}.
\end{align*}
\end{lemma}
The above lemma cannot be applied when $\mu=0$ (since then $\varepsilon<0$).
In this case, we use the following classical result in the theory of
Diophantine approximation, which is a consequence of the well-known Legendre
criterion; see \cite[Theorem~8.2.4]{13}.
\begin{lemma}\label{CF}
Let $\mathcal{S}$ be a positive integer, let $x$ be an irrational number with
continued fraction expansion $x=[a_0;a_1,a_2,\dots]$, and let
$P_0/Q_0,\;P_1/Q_1,\dots$ be its convergents. Let $N$ be a non-negative integer
such that $Q_N>\mathcal{S}$, and put
\[
C(\mathcal{S}) := \max\{a_i : i=0,1,\dots,N\}.
\]
Then
\[
\left| x-\frac{y}{z}\right| > \frac{1}{(C(\mathcal{S})+2)\,z^{2}}
\]
for every pair $(y,z)$ of integers with $0<z<\mathcal{S}$.
\end{lemma}
\section{ Proof of Theorem \ref{maint}}
\subsection{Preparatory step}\label{sub3.1}
We assume that $m\geq 2$ and $n\geq 2$. Since $k,\ell\geq 1$, we have $n\geq 2$, $n+k\geq 3$ and
$n+k+\ell\geq 4$, and therefore
\[
L_r=L_m^{n+k+\ell}+L_m^{n+k}+L_m^{n}\geq 3^4+3^3+3^2=117>L_9=76.
\]
Hence $r\geq 10$, and so
\[
|\kappa|^r\leq|\kappa|^{10}<0.0082.
\]
Then, using Corollary \ref{gineq}, we compare the left and right sides of
equation \eqref{eq.main}, which gives
\[
\alpha^{(m+1)(n+k+\ell)+3}>L_m^{n}+L_m^{n+k}+L_m^{n+k+\ell}=L_r>\alpha^{r-1}
\]
and
\[
\alpha^{(m-1)(n+k+\ell)}<L_m^{n}+L_m^{n+k}+L_m^{n+k+\ell}=L_r<\alpha^{r+1}.
\]
These imply that
\begin{align}
r&\leq 3+(m+1)(n+k+\ell), \label{3.1}\\
r&\geq (m-1)(n+k+\ell). \label{3.2}
\end{align}
We now rewrite equation \eqref{eq.main} as
\[
\alpha^r-L_m^{n+k}(1+L_m^{\ell})=L_m^{n}-\kappa^r ,
\]
which leads to

\[
0<L_m^{n}-0.0082<L_m^{n}-|\kappa|^r\leq\alpha^r-L_m^{n+k}(1+L_m^{\ell})\leq L_m^{n}+|\kappa|^r
<L_m^{n}+0.0082<1.00092\,L_m^{n},
\]
and hence
\[
0<\alpha^r-L_m^{n+k}(1+L_m^{\ell})<1.00092\,L_m^{n}.
\]
Dividing both sides of this inequality by $L_m^{n+k}(1+L_m^{\ell})$, we get
\begin{equation}\label{3.3}
0<\alpha^{r}L_m^{-(n+k)}(1+L_m^{\ell})^{-1}-1<\frac{1.00092}{L_m^{k+\ell}}.
\end{equation}
In addition, rearranging equation \eqref{eq.main} as
\[
\alpha^r-L_m^{n+k+\ell}=L_m^{n+k}+L_m^{n}-\kappa^r
\]
yields
\[
0<L_m^{n+k}+L_m^{n}-0.0082<L_m^{n+k}+L_m^{n}-|\kappa|^r\leq\alpha^r-L_m^{n+k+\ell}\leq L_m^{n+k}+L_m^{n}+|\kappa|^r
<\frac{4}{3}L_m^{n+k}+0.0082<1.34\,L_m^{n+k},
\]
and hence
\[
0<\alpha^r-L_m^{n+k+\ell}<1.34\,L_m^{n+k}.
\]
Dividing both sides of the preceding inequality by $L_m^{n+k+\ell}$, we obtain
\begin{equation}\label{3.4}
0<\alpha^{r}L_m^{-(n+k+\ell)}-1<\frac{1.34}{L_m^{\ell}}.
\end{equation}
\subsection{Applications of Matveev's and Laurent's theorems}\label{section3.2}
At this stage, we apply Lemma \ref{Matveev} to obtain a lower bound for
\begin{align*}
    \alpha^{r} L_m^{-(n+k)} (1 + L_m^\ell)^{-1} - 1. 
\end{align*}
Let us choose:
\[
\xi_{1} := \alpha, \quad \xi_{2} := L_m, \quad \xi_{3} := 1 + L_m^\ell,
\]
and 
\[
c_1 := r, \quad c_2 := -(n + k), \quad c_3 := -1.
\]
Since \( \xi_{1} \), \( \xi_{2} \), and \( \xi_{3} \) belong to the real quadratic number field \( \mathbb{K} = \mathbb{Q}(\sqrt{5}) \), we set \( d_\mathbb{K} = 2 \). So we take
\[
  \Delta := \alpha^r L_m^{-(n+k)} (1 + L_m^\ell)^{-1} - 1 .
\]
By \eqref{3.3} we have $\Delta>0$, and in particular $\Delta\neq 0$. We have
\[
h(\xi_{1}) = \frac{1}{2} \log \alpha, \quad h(\xi_{2}) = \log L_m, \quad h(\xi_{3}) = \log(1 + L_m^\ell).
\]
Then, we can take
\[
A_1 := \log \alpha, \quad A_2 := 2 \log L_m, \quad A_3 := 2(m+1)(\ell+1)\log \alpha.
\]
Using inequality \eqref{3.2} and the fact that \( T \geq \max \{ r, n + k, 1 \} \), we can choose \( T := r \).
Then from inequality \eqref{Matveev ineq} we get
\begin{equation}\label{in3.5}
\Delta>\exp(-W(1+\log r)\log L_m(m+1)(\ell+1)),
\end{equation}
where
\[
W=1.4\cdot30^6\cdot3^{4.5}\cdot2^4
(1+\log 2)(\log\alpha)^2.
\]

By then combining inequalities \eqref{3.3} and \eqref{in3.5}, we obtain
\begin{align*}
\frac{1.00092}{L_m^{k+\ell}}>\exp\bigg({-W(1+\log(r))\log L_m(m+1)(\ell+1)}\bigg)
\end{align*}
this indicates that
\begin{align}\label{k+l}
    k+\ell<9\cdot10^{11}(1+\log(r))(m+1)(\ell+1).
\end{align}

Next, we apply Lemma \ref{Laurent} to get a lower bound for
\begin{align*}
     r\log\alpha-(n+k+\ell)\log L_m.
\end{align*}
Let us take
\[
b_1 = n + k + \ell,\quad b_2 = r,
\]
and
\[
 \gamma_1 = L_m,\quad \gamma_2 = \alpha.
\]
Thus, we take
\begin{align*}
 \Lambda :=r\log\alpha-(n+k+\ell)\log L_m.
\end{align*}
Then $e^{\Lambda}-1=\alpha^{r}L_m^{-(n+k+\ell)}-1>0$ by inequality \eqref{3.4}, so $\Lambda>0$.
Since $x < e^x - 1$ for $x > 0$, taking $x=\Lambda$ and using inequality \eqref{3.4} again, we get
\begin{align}\label{I.3.6}
   0< \Lambda<\frac{1.34}{L_m^{\ell}}.
\end{align}
Since $L_m\ge L_2=3$ for $m\ge 2$, both $\gamma_1=L_m$ and
$\gamma_2=\alpha$ are real algebraic numbers greater than $1$. They are
multiplicatively independent. Indeed, let $a,b$ be integers such that
$\alpha^{b}L_m^{a}=1$. We show that $a=b=0$. If $b\neq0$, then replacing
$(a,b)$ by $(-a,-b)$ if necessary, we may assume that $b>0$. Then
$\alpha^{b}=L_m^{-a}\in\mathbb{Q}$, which contradicts
$2\alpha^{b}=L_b+F_b\sqrt5$ with $F_b\ge1$. Hence $b=0$, so $L_m^{a}=1$,
and since $L_m>1$ we get $a=0$.

Since $\gamma_1=L_m\in\mathbb{Q}$, we have
$\mathbb{Q}(\gamma_1,\gamma_2)=\mathbb{Q}(\alpha)$, and therefore
\[
  D=[\mathbb{Q}(\gamma_1,\gamma_2):\mathbb{Q}]=[\mathbb{Q}(\alpha):\mathbb{Q}]=2 .
\]
We have
\[
  h(\gamma_1)=\log L_m,\qquad h(\gamma_2)=\tfrac12\log\alpha .
\]
Since $\log L_m\ge\log 3>\tfrac12$ and
$\tfrac12\log\alpha=\frac{\log\alpha}{D}<\tfrac12=\frac1D$, we can take
\[
  h_1:=\log L_m,\qquad h_2:=\tfrac12 .
\]
Using inequality~\eqref{3.2} and $m\ge 2$, we have $n+k+\ell\le r$, so
\[
  \frac{|b_1|}{Dh_2}+\frac{|b_2|}{Dh_1}
  = n+k+\ell+\frac{r}{2\log L_m}
  \le r+\frac{r}{2\log 3}<1.46\,r .
\]
Hence we can take $b'=1.46\,r$. Applying inequality~\eqref{Laurent-ineq}
and comparing it with~\eqref{I.3.6}, we obtain
\begin{align}\label{l}
    \ell<144\left( \max\left\{ \log(1.46r) + 0.38,\ 15 \right\} \right)^2.
\end{align}

\subsubsection{Upper bounds for \texorpdfstring{$r$ and $\ell$}{r and l}}

In this step, we find numerical upper bounds for $r$ and $\ell$.

\noindent\emph{Case 1: $r>\frac{e^{14.62}}{1.46}$.} Then inequality \eqref{l} implies
\begin{align}\label{I.3.9}
    \ell<144\left(\log(1.46r) + 0.38 \right)^2.
\end{align}

Using \eqref{k+l} together with \eqref{I.3.9}, and the following bounds on $m$ and $n$ obtained from inequality \eqref{2.1},
\[
  m < 1 + \frac{\log r}{\log \alpha}
  \qquad\text{and}\qquad
  n< 1 + \frac{\log \frac{r}{2}}{\log \alpha},
\]
we obtain, from inequality \eqref{3.1},
\begin{align}\label{r}
    r< 3+\left(2+\frac{\log r}{\log \alpha}\right)
    \left(
    1+\frac{\log \frac{r}{2}}{\log \alpha}
    +9\cdot10^{11}(1+\log(r))
    \left(2+\frac{\log r}{\log \alpha}\right)
    \left(144(\log(1.46r) + 0.38)^2+1\right)
    \right).
\end{align}
Consequently, we get the following upper bound:
\begin{align*}
    r<2.79\cdot10^{23}.
\end{align*}
\begin{remark}
Inequality \eqref{r} need not hold for every integer $r<2.79\cdot10^{23}$.
What matters is that every integer $r$ satisfying \eqref{r} is smaller than
this bound. Since $r$ is a component of any solution of \eqref{eq.main}, the
bound $r<2.79\cdot10^{23}$ holds for all possible solutions of \eqref{eq.main}.
\end{remark}
Considering the bound $2.79\cdot10^{23}$ in inequality \eqref{I.3.9}, we obtain
\begin{align*}
\ell\leq 431553.
\end{align*}
\noindent\emph{Case 2: $r\leq\frac{e^{14.62}}{1.46}$.} Then inequality \eqref{l} yields
\begin{align*}
\ell<32400.
\end{align*}
In this case we also have directly
\begin{align*}
r\leq\frac{e^{14.62}}{1.46}<2.79\cdot10^{23}.
\end{align*}
So, in both cases
\begin{align}\label{lu}
    \ell\leq 431553,
\end{align}
and
\begin{equation}\label{rh}
r<2.79\cdot10^{23}.
\end{equation}

\subsubsection{Upper bounds for \texorpdfstring{$m$, $n$ and $k$}{m, n and k}}
Here, we establish explicit numerical upper bounds for $m$, $n$, and $k$.

Combining \eqref{rh} with \eqref{2.1}, we obtain the following upper bounds for $m$ and $n$:
\begin{equation*}
\log(m) + (m - 1) \log(\alpha)<\log(2.79\cdot10^{23})
\end{equation*}
\begin{equation*}
\log(2) + (n - 1) \log(\alpha)< \log(2.79\cdot10^{23})
\end{equation*}
Consequently, it follows that:
\begin{equation}\label{3.11}
    m\leq 103,\,n\leq 111.
\end{equation}
Following this, using \eqref{lu} and \eqref{rh}, and \eqref{3.11} in \eqref{k+l} we get
\begin{align}\label{3.12}
    k<2.23\cdot10^{21}.
\end{align}
\subsection{Reducing the bound on \texorpdfstring{$\ell$}{l}}\label{section3.3}
We now reduce the large upper bound for $\ell$ found in \eqref{lu}.

Dividing both sides of inequality \eqref{I.3.6} by
$(n+k+\ell)\log{\alpha}$, we obtain
\begin{align}\label{forCF}
0 < \left|\frac{\log L_m}{\log \alpha}-  \frac{r}{n+k+\ell}\right| < \frac{1.34}{L_m^{\ell} \cdot (n+k+\ell) \log\alpha}
\end{align}
Here, we apply Lemma~\ref{CF} with
\[
  x_m=\frac{\log L_m}{\log\alpha},
\]
where $m$ satisfies $2\le m\le 103$ by \eqref{3.11} and $m\not\equiv 0\pmod 3$ by \eqref{m}. Moreover, $x_m$ is irrational. Otherwise, writing $x_m=y/z$ with positive
integers $y,z$, we would obtain $L_m^{z}=\alpha^{y}$, which is impossible
because $L_m$ and $\alpha$ are multiplicatively independent.

Utilizing inequalities \eqref{lu}, \eqref{3.11} and \eqref{3.12}, we obtain
\[
n+ k+\ell < 431664 + 2.23 \cdot 10^{21}.
\]
Set
\[
\mathcal{S}= 431664 + 2.23 \cdot 10^{21}.
\]
We then determine a positive integer \(N_m\) such that
\[
Q^{(m)}_{N_m} > \mathcal{S},
\]
and define
\[
C^{(m)}(\mathcal{S}) := \max \left\{ a^{(m)}_i \mid i = 0, 1, 2, \ldots, N_m \right\}, \quad m = 2,4,5,7 \ldots,101, 103.
\]
Thus, for all \(m \le 103\) with \(m \not\equiv 0 \pmod{3}\), we have
\begin{equation}\label{CFA}
\left| x_m - \frac{r}{n+k+\ell} \right| 
> \frac{1}{\left(C^{(m)}(\mathcal{S}) + 2\right)(n+k+\ell)^2}.
\end{equation}
Combining inequalities \eqref{forCF} and \eqref{CFA}, we obtain
\begin{equation*}
  L_m^{\ell}<\frac{1.34\,\bigl(C^{(m)}(\mathcal{S})+2\bigr)}{\log\alpha}\,(n+k+\ell),
\end{equation*}
which implies
\begin{equation}\label{lrdb}
  L_m^{\ell}<\frac{1.34\,\bigl(C^{(m)}(\mathcal{S})+2\bigr)}{\log\alpha}\,
  \bigl(111+2.23\cdot 10^{21}+\ell\bigr)
\end{equation}
for all $m\le 103$ with $m\not\equiv 0\pmod 3$.

For each of these $m$ we computed the convergents of the continued fraction
expansion of $x_m=\frac{\log L_m}{\log\alpha}$ up to the first convergent denominator
$Q^{(m)}_{N_m}>\mathcal{S}$, together with the corresponding value of
$C^{(m)}(\mathcal{S})$. The computation was done in Python with interval
arithmetic, so every partial quotient is certified. Solving \eqref{lrdb} for
$\ell$ for each such $m$, the largest bound occurs at $m=2$. In this case
$N_2=45$,
\[
Q^{(2)}_{45}=4044583605828766763810>\mathcal{S}, \qquad C^{(2)}(\mathcal{S})=161,
\]
and \eqref{lrdb} gives $\ell\le 50$. Hence
\begin{equation}\label{Lbofl}
  \ell\le 50
\end{equation}
for all such $m$.
\subsection{Reducing the bound on \texorpdfstring{$k$}{k}}
We now apply Lemma~\ref{BD} to reduce the upper bound for \(k\) given in \eqref{3.12}.
Let
\begin{align*}
    \eta:=r\log \alpha-(n+k)\log L_m-\log (L_m^\ell+1).
\end{align*}
It is clear that $\Delta=e^{\eta}-1$. Since $\Delta>0$, it follows that $\eta>0$, and since $\eta<e^{\eta}-1=\Delta$, inequality \eqref{3.3} gives
\[
0<\eta<\Delta<\frac{1.00092}{L_m^{k+\ell}}<\frac{1.00092}{L_m^{k}},\,\ m\ge 2.
\]
Hence, for all $m\ge 2$,
\begin{align*}
0<\left|(n+k)\log L_m-r\log \alpha+\log (L_m^\ell+1)\right|<\frac{1.00092}{L_m^{k}}.
\end{align*}
Dividing the preceding inequality by $\log\alpha$, we arrive at
\begin{align}\label{ink}
0<\left|(n+k)\frac{\log L_m}{\log \alpha}-r+\frac{\log (L_m^\ell+1)}{\log \alpha}\right|<\frac{1.00092}{\log \alpha\cdot L_m^{k}}.
\end{align}

Now, letting
\[
(u,\Gamma_m,v,\mu_{m,\ell},A,B_m,\omega,M)
=
\left(
n+k,\;
\frac{\log L_m}{\log \alpha},\;
r,\;
\frac{\log (L_m^\ell+1)}{\log \alpha},\;
\frac{1.00092}{\log \alpha},\;
L_m,\;
k,\;
111+2.23\cdot10^{21}
\right),
\]
we apply Lemma~\ref{BD} to each of the \(3400\) inequalities obtained from \eqref{ink}, considering $2\le m\le 103$ by \eqref{3.11}, $m\not\equiv 0\pmod 3$ by \eqref{m}, and \(1\le \ell\le50\) by \eqref{Lbofl}. 
Here $\Gamma_m$ is irrational, as shown in Section~\ref{section3.3}. For every
pair $(m,\ell)$ we computed the convergents of
\[
  \Gamma_m=\frac{\log L_m}{\log\alpha}
\]
in Python, using the same interval arithmetic as in Section~\ref{section3.3}.
For each pair we took the first convergent denominator $Q_i(m,\ell)$ with
\[
  Q_i(m,\ell)>6M \quad\text{and}\quad \varepsilon(m,\ell)>0,
\]
where the sign of $\varepsilon$ was certified by a rigorous lower bound.

Lemma~\ref{BD} implies that, for each fixed pair $(m,\ell)$, if
inequality \eqref{ink} admits a solution, then
\[
k<
\frac{\log\!\left(\frac{A Q_i(m,\ell)}{\varepsilon(m,\ell)}\right)}
{\log L_m}.
\]
Thus, for each pair $(m,\ell)$, Lemma~\ref{BD} gives an explicit upper
bound for $k$. Taking the largest of these bounds over all pairs with
\[
2\le m\le 103,\quad m\not\equiv 0\pmod 3,\quad 1\le \ell\le 50,
\]
we obtain
\begin{align}\label{klb}
k\le 52.
\end{align}
\begin{remark}\label{bounds-m-n-ell-k}
For later use, we record the following bounds:
\begin{align}
2\le m&\le 103,\qquad
2\le n\le 111,\qquad
1\le \ell\le 50,\qquad
1\le k\le 52.
\end{align}
\end{remark}
\subsection{Final bounds and search for solutions}
Using the bounds from Remark~\ref{bounds-m-n-ell-k} in inequality
\eqref{3.1}, we obtain
\[
  r\le 3+(m+1)(n+k+\ell)\le 3+104\cdot(111+52+50)=22155.
\]
Next, we use this bound to sharpen the bounds on $m$ and $n$. Considering
$r\le 22155$ in \eqref{2.1} and using $n\ge 2$ and $m\ge 2$, we obtain
\begin{align*}
  \log m+(m-1)\log\alpha &< \log (22155),\\
  \log 2+(n-1)\log\alpha &< \log (22155).
\end{align*}
Hence
\[
  m\le 16,\qquad n\le 20.
\]
Now, with these bounds, together with $k\le 52$ and $\ell\le 50$, inequality
\eqref{3.1} gives
\begin{align}\label{rlast}
  r\le 3+17\cdot(20+52+50)=2077.
\end{align}
Since $m\not\equiv 0\pmod 3$, we have
\[
  m\in\{2,4,5,7,8,10,11,13,14,16\},\quad
  2\le n\le 20,\quad 1\le k\le 52,\quad 1\le\ell\le 50.
\]
It remains to search for solutions of equation \eqref{eq.main} in this finite
range. In Section~\ref{sub3.1} we showed that $r\ge 10$, and
by inequality \eqref{rlast} we have $r\le 2077$. Hence any solution of \eqref{eq.main} has its
left-hand side among $L_{10},\dots,L_{2077}$. Using exact integer arithmetic in
Python, we generated these Lucas numbers. Then, for each of the
$494\,000$ quadruples $(m,n,k,\ell)$ in the range above, we computed
\[
  L_m^{n+k+\ell}+L_m^{n+k}+L_m^{n},
\]
found the Lucas number $L_j$ with $10\le j\le 2077$ closest to $L_m^{n+k+\ell}+L_m^{n+k}+L_m^{n}$, and
checked whether $L_m^{n+k+\ell}+L_m^{n+k}+L_m^{n}-L_j=0$. The difference was nonzero in every case, so
no quadruple gives a solution. Thus equation \eqref{eq.main} has no solutions with
$m,n\ge 2$ and $k,\ell\ge 1$, which completes the proof of
Theorem~\ref{maint}.
 
\section{Conclusion}

In this paper, we proved that the Diophantine equation
\[
L_r=L_m^{n+k+\ell}+L_m^{n+k}+L_m^n
\]
has no solutions in positive integers \(r,m,n,k,\ell\), under the conditions \(m,n\geq 2\) and \(k,\ell\geq 1\). The case \(n=1\), however, is not covered by our theorem and remains open. In this case, Lemma~\ref{ED} does not provide a lower bound for \(r\), and a different approach seems to be necessary (see Remark~\ref{n=1}).

We also leave some interesting questions for future research. One direction is to extend the equation to Lucas sequences of the first and second kinds. Let \(a,b\) be relatively prime integers with \(b\neq 0\), and let \(\zeta,\theta\) be the roots of \(x^2-ax-b\). Assume that \(\zeta/\theta\) is not a root of unity, so that the corresponding sequences are non-degenerate. Define
\[
\begin{aligned}
U_0&=0,\qquad U_1=1,\\
U_j&=aU_{j-1}+bU_{j-2},\qquad j\geq 2,
\end{aligned}
\]
and
\[
\begin{aligned}
V_0&=2,\qquad V_1=a,\\
V_j&=aV_{j-1}+bV_{j-2},\qquad j\geq 2.
\end{aligned}
\]
The Fibonacci and Lucas sequences correspond to \(a=b=1\). It would be interesting to study analogues of \eqref{eq.main} involving terms of \(U_j\) and \(V_j\). The divisibility results of Onphaeng and Pongsriiam \cite{15}, which deal with powers of \(U_j\), powers of \(V_j\), and mixed cases, may provide a starting point for obtaining inequalities similar to \eqref{2.1}. However, this extension remains to be investigated.

Another interesting question is to consider representations of a Lucas number as a sum of four or more powers of another Lucas number. Extending our method to equations with more terms would require additional applications of Matveev's theorem, followed by further reduction steps. This would introduce additional variables and make the reduction process and computations considerably more complicated, likely requiring new ideas to handle such equations.

\section*{Author Contributions}
All authors have accepted responsibility for the entire content of this manuscript and approved its submission.

\section*{Conflict of interest}
The authors state no conflict of interest.

\section*{Data Availability}
Some of the calculations in this study were performed using Python. The codes
necessary to reproduce these calculations are publicly available at Zenodo:
\url{https://doi.org/10.5281/zenodo.25429369}.

\section*{Funding}
No funding was received for this work.


\begin{thebibliography}{99}
\bibitem{1}
A. Baker and H. Davenport, The equations $3x^2-2=y^2$ and $8x^2-7=z^2$,
\textit{Quart. J. Math. Oxford Ser. (2)} \textbf{20} (1969), 129--137.

\bibitem{2}
J. J. Bravo, C. A. G\'omez and F. Luca, Powers of two as sums of two $k$-Fibonacci numbers,
\textit{Miskolc Math. Notes} \textbf{17} (2016), 85--100.

\bibitem{3}
Y. Bugeaud, F. Luca, M. Mignotte and S. Siksek, Fibonacci numbers at most one away from a perfect power,
\textit{Elem. Math.} \textbf{63} (2008), 65--75.

\bibitem{4}
Y. Bugeaud, M. Mignotte and S. Siksek, Classical and modular approaches to exponential Diophantine equations. I, Fibonacci and Lucas perfect powers,
\textit{Ann. of Math. (2)} \textbf{163} (2006), 969--1018.

\bibitem{5}
A. Dujella and A. Peth\H{o}, A generalization of a theorem of Baker and Davenport,
\textit{Quart. J. Math. Oxford Ser. (2)} \textbf{49} (1998), 291--306.

\bibitem{6}
S. S. Ibrahimov and N. I. Mahmudov, On a Diophantine equation involving Lucas numbers, preprint, arXiv:2506.14379 (2025).

\bibitem{7}
S. S. Ibrahimov and N. I. Mahmudov, On the Diophantine equation $F_n=F_\ell^k(F_\ell^m-1)$,
\textit{Publ. Math. Debrecen} \textbf{109} (2026), 491--505.

\bibitem{8}
T. Koshy, Fibonacci and Lucas Numbers with Applications,
Pure and Applied Mathematics (New York), \textit{Wiley-Interscience, New York}, 2001.

\bibitem{9}
M. Laurent, Linear forms in two logarithms and interpolation determinants II,
\textit{Acta Arith.} \textbf{133} (2008), 325--348.

\bibitem{10}
F. Luca and P. St\u{a}nic\u{a}, Fibonacci numbers of the form $p^a\pm p^b$,
\textit{Congr. Numer.} \textbf{194} (2009), 177--183.

\bibitem{11}
F. Luca and L. Szalay, Fibonacci numbers of the form $p^a\pm p^b+1$,
\textit{Fibonacci Quart.} \textbf{45} (2007), 98--103.

\bibitem{12}
E. M. Matveev, An explicit lower bound for a homogeneous rational linear form in logarithms of algebraic numbers. II,
\textit{Izv. Math.} \textbf{64} (2000), 1217--1269.

\bibitem{13}
M. R. Murty and J. Esmonde, Problems in Algebraic Number Theory, 2nd ed.,
Graduate Texts in Mathematics \textbf{190}, \textit{Springer-Verlag, New York}, 2005.

\bibitem{14}
K. Onphaeng and P. Pongsriiam, The converse of exact divisibility by powers of the Fibonacci and Lucas numbers,
\textit{Fibonacci Quart.} \textbf{56} (2018), 296--302.

\bibitem{15}
K. Onphaeng and P. Pongsriiam, Exact divisibility by powers of the integers in the Lucas sequences of the first and second kinds, \textit{AIMS Math.} \textbf{6} (2021), 11733--11748.

\bibitem{16}
A. Peth\H{o} and R. F. Tichy, $S$-unit equations, linear recurrences and digit expansions,
\textit{Publ. Math. Debrecen} \textbf{42} (1993), 145--154.

\end{thebibliography}
\end{document}